\documentclass[11pt,reqno]{amsart}

\usepackage{amsfonts, amsthm, amsmath}
\allowdisplaybreaks[4]

\usepackage{rotating}

\usepackage{tikz}

\usepackage{graphics}

\usepackage{amssymb}

\usepackage{circledsteps}

\usepackage{amsmath}

\usepackage{amscd}

\usepackage[latin2]{inputenc}

\usepackage{t1enc}

\usepackage[mathscr]{eucal}

\usepackage{indentfirst}

\usepackage{graphicx}

\usepackage{graphics}

\usepackage{pict2e}

\usepackage{mathrsfs}

\usepackage{enumerate}

\usepackage[pagebackref]{hyperref}
\hypersetup{colorlinks=true}
\usepackage{cite}
\usepackage{color}
\usepackage{epic}
\usepackage{hyperref} 
\usepackage{framed}
\usepackage{mathabx}

\numberwithin{equation}{section}
\theoremstyle{plain}

\newtheorem{theorem}{Theorem}[section]

\newtheorem{lemma}[theorem]{Lemma}

\theoremstyle{definition}

\newtheorem{conj}[theorem]{Conjecture}

\newtheorem{?}[theorem]{Problem}

\newtheoremstyle{named}{}{}{\itshape}{}{\bfseries}{.}{.5em}{#1\thmnote{ #3}}
\theoremstyle{named}

\newcommand{\orcid}[1]{\href{https://orcid.org/#1}{\textsuperscript{\textregistered}}}

\newcommand{\f}[1]{\ifthenelse{\equal{#1}{1}}{(q;q)_\infty}{(q^{#1};q^{#1})_{\infty}}}

\def\bN{\mathbb{N}}

\begin{document}
\title[Proof of a Conjecture on Missing Integers]{Proof of a Conjecture on Missing Integers in Overpartition $k$-Tuples}

\author[H. Li]{Haijun Li
}
\address[Haijun Li]{College of Mathematics and Statistics, Chongqing University, Chongqing 401331, P.R. China}
\email{lihaijun@cqu.edu.cn; lihaijune@163.com}

\date{\today}

\begin{abstract}
We prove both parts of a conjecture of Kalita and Saikia on congruences modulo powers of two for the parity bias of missing integers in ordered tuples of overpartitions. By expanding the generating functions modulo powers of two and applying an elementary divisor-series identity, we reduce both assertions to parity properties of divisor functions and sums of squares.
\end{abstract}


\maketitle
\section{Introduction}\label{sec:intro}

Throughout this paper, we adopt the following standard $q$-series notation:
\begin{align*}
&(a; q)_n := \prod_{k=0}^{n-1} (1 - aq^k),\quad  (a; q)_\infty := \prod_{k=0}^{\infty} (1 - aq^k), \quad |q| < 1,\\
&(a_1, \ldots, a_m; q)_n := (a_1; q)_n \cdots (a_m; q)_n, \qquad n \in \mathbb{N}_0 \cup \{\infty\},
\end{align*}
where we denote the set of positive integers as $\bN$ and define $\bN_0=\bN\cup\{0\}$.

An overpartition of $n$ is a partition of $n$ in which the first occurrence of each distinct part may be overlined. A positive integer is called a missing integer of an overpartition if it is smaller than the largest part and does not occur as a part size. For an overpartition $\pi$, let $s(\pi)$ denote the number of its missing integers. For $k,N\ge1$, define
\[
M_k(N):=\sum_{\substack{(\pi_1,\dots,\pi_k)\\ |\pi_1|+\cdots+|\pi_k|=N}}
(-1)^{s(\pi_1)+\cdots+s(\pi_k)},
\]
where the sum runs over all ordered $k$-tuples of overpartitions of total size $N$. We also write $M(N):=M_1(N)$. As shown by Kalita and Saikia \cite{KalitaSaikia26}, we have
\begin{equation}\label{eq:genMk}
\sum_{N\ge0} M_k(N)q^N
=\left(\frac{(-3q;q)_\infty}{(-q;q)_\infty}\right)^k.
\end{equation}
Earlier congruences for the one-colour function $M(n)$ modulo powers of $2$ were proved by Bhoria, Eyyunni, and Santra \cite{BES26} and by Sarmah and Kalita \cite{SK26}; the standard background on overpartitions is given in \cite{CL04}.
We denote the series appearing in \eqref{eq:genMk} by
\[
F(q):=\frac{(-3q;q)_\infty}{(-q;q)_\infty},
\]
so that $\sum_{N\ge0}M_k(N)q^N=F(q)^k$.

In their concluding remarks, Kalita and Saikia stated the following conjecture.

\begin{conj}[{\cite[Conjecture 6.1]{KalitaSaikia26}}]\label{conj:main}
Let $k,N\ge1$.
\begin{enumerate}
\item If $k\equiv1\pmod4$ and $N\equiv3,5\pmod8$, then
\[
M_k(4N)\equiv M_k(N)\pmod{32}.
\]
\item If $k\equiv4\pmod8$ and $N\equiv5\pmod8$, then
\[
M_k(4N)\equiv M_k(N)\pmod{128}.
\]
\end{enumerate}
\end{conj}

The purpose of this paper is to prove both parts of Conjecture~\ref{conj:main}. For the first part, we reduce an arbitrary $k\equiv1\pmod4$ to $k=1$ modulo $32$ and then use an exact identity for the second elementary symmetric function associated with the product defining the generating function. For the second part, an expansion modulo $128$ yields a closed congruence for $M_4(n)$ in terms of the classical divisor functions $d(n)$ and $\sigma_1(n)$ and the number of representations by four squares; after treating $k=4$, the same reduction modulo $128$ handles all $k\equiv4\pmod8$. The restrictions on $N$ enter through elementary parity properties of sums of two and four squares.

\section{Preliminaries}\label{sec:prelim}

We set
\[
\phi(q):=\sum_{m\in\mathbb{Z}}q^{m^2},\qquad
A(q):=\sum_{m\ge1}(-1)^m q^{m^2},\qquad
B(q):=\sum_{m\ge1}\frac{q^m}{1-q^m}=\sum_{n\ge1}d(n)q^n,
\]
where $d(n)$ is the number of positive divisors of $n$. Also put
\[
P(q):=\prod_{m\ge1}\left(1+\frac{4q^m}{1-q^m}\right).
\]
Since $\phi(-q)=1+2A(q)$, the proof of Lemma 3.1 of \cite{KalitaSaikia26} gives
\begin{equation}\label{eq:factor}
F(q)=\phi(-q)P(q).
\end{equation}
We record this factorization as the starting point of all of our expansions.

For $m\ge1$ and $n\ge1$, let
\[
r_m(n):=\#\{(a_1,\dots,a_m)\in\bN^m:\ a_1^2+\cdots+a_m^2=n\},
\]
and let $R_m(n)$ denote the corresponding number of representations with integer coordinates, allowing zero coordinates. In particular, $r_1(n)=1$ if $n$ is a square and $r_1(n)=0$ otherwise. Since $x^2\equiv x\pmod2$ for every integer $x$, the coefficient of $q^n$ in $A(q)^m$ is $(-1)^n r_m(n)$:
\begin{equation}\label{eq:Am}
A(q)^m=\sum_{n\ge1}(-1)^n r_m(n)q^n,\qquad m\ge1.
\end{equation}

Let $x_m:=q^m/(1-q^m)$, and let $e_r(q)$ be the $r$-th elementary symmetric function in the variables $x_1,x_2,\dots$. Then
\[
P(q)=\prod_{m\ge1}(1+4x_m)=1+4e_1(q)+16e_2(q)+64e_3(q)+\cdots,
\]
with $e_1(q)=B(q)$. We need the following exact identity.

\begin{lemma}\label{lem:e2}
For every $n\ge1$,
\[
2[q^n]e_2(q)=[q^n]B(q)^2-\sigma_1(n)+d(n),
\]
where $\sigma_1(n):=\sum_{d\mid n}d$.
\end{lemma}

\begin{proof}
Since $B(q)=\sum_{m\ge1}x_m$, we have
\[
B(q)^2=\sum_{m\ge1}x_m^2+2e_2(q).
\]
Now
\[
x_m^2=\left(\frac{q^m}{1-q^m}\right)^2=\sum_{t\ge2}(t-1)q^{tm}.
\]
Therefore
\[
[q^n]\sum_{m\ge1}x_m^2
=\sum_{\substack{m\mid n\\ n/m\ge2}}\left(\frac{n}{m}-1\right)
=\sum_{m\mid n}\left(\frac{n}{m}-1\right)
=\sigma_1(n)-d(n),
\]
because the term with $n/m=1$ is zero. Subtracting this identity from the coefficient of $q^n$ in $B(q)^2$ proves the lemma.
\end{proof}

We also use the following elementary facts, all of which are contained in Lemmas 3.4, 3.5, and 5.1 of \cite{KalitaSaikia26}.

\begin{lemma}\label{lem:facts}
Let $N\ge1$.
\begin{enumerate}
\item For $i=1,2,3$, we have $r_i(4N)=r_i(N)$.
\item If $N\equiv3\pmod8$, then $r_1(N)=r_2(N)=0$, $d(N)$ is even, and
\[
r_3(N)\equiv \frac{d(N)}{2}\pmod2.
\]
If $N\equiv5\pmod8$, then $r_1(N)=0$, $r_2(N)$ is even, and $d(N)$ is even.
\item For $N\equiv3\pmod8$, if
\[
R(N):=\#\{(a,b)\in\bN^2:\ a^2+2b^2=N\},
\]
then
\[
R(N)\equiv \frac{d(N)}{2}\pmod2.
\]
\end{enumerate}
\end{lemma}

Part (iii) is implicit in the proof of Lemma 3.5 of \cite{KalitaSaikia26}: modulo $2$, the series $\sum_{n\ge1}q^{n^2}$ cubed equals $\left(\sum_{n\ge1}q^{n^2}\right)\left(\sum_{n\ge1}q^{2n^2}\right)$, so $r_3(N)\equiv R(N)\pmod2$; combining this with (ii) gives (iii). The remaining assertions follow by the usual modulo $4$ and modulo $8$ restrictions on squares, together with the fact that $d(N)$ is odd precisely when $N$ is a square.

We also recall Jacobi's four-square theorem (see, for example, \cite{Hir17}), in the form
\begin{equation}\label{eq:jacobi4}
R_4(n)=8\sum_{\substack{d\mid n\\ 4\nmid d}}d.
\end{equation}
We shall use the Jacobi two-square theorem in the elementary form $r_2(N)=d_1(N)-d_3(N)$ for odd non-squares $N$, where $d_j(N)$ denotes the number of positive divisors of $N$ congruent to $j\pmod4$.

\section{The congruence for $k\equiv1\pmod4$}\label{sec:part1}

In this section we prove the first assertion of Conjecture~\ref{conj:main}.

\subsection{Reduction to $k=1$}

Let $k=1+4m$, where $m\ge0$. From $\phi(-q)=1+2A(q)$ and $P(q)=1+4B(q)+16e_2(q)+\cdots$, we have
\[
\phi(-q)^4\equiv1+8A+24A^2+16A^4\pmod{32}
\]
and
\[
P(q)^4\equiv1+16B\pmod{32}.
\]
Consequently,
\[
F(q)^4\equiv1+8A+24A^2+16A^4+16B\pmod{32}.
\]
We may therefore write $F(q)^4=1+8W(q)$ with $W(q)\in\mathbb{Z}[[q]]$ and
\[
W(q)\equiv A+3A^2+2A^4+2B\pmod4.
\]
Because $d(n)$ is odd exactly when $n$ is a square, we have $B(q)\equiv A(q)\pmod2$, so that $2B\equiv2A\pmod4$ and
\[
W(q)\equiv3A+3A^2+2A^4\pmod4.
\]
For $j\ge2$, the term $8^j$ is divisible by $32$, and hence
\[
F(q)^{4m}=(1+8W)^m\equiv1+8mW\pmod{32}.
\]
Since $F(q)\equiv1+2A(q)\pmod4$, it follows that
\begin{equation}\label{eq:Fk-F}
F(q)^k-F(q)
\equiv 8m(3A+A^2+2A^3+2A^4)\pmod{32}.
\end{equation}

Now let $N\equiv3,5\pmod8$. We compare the coefficients of $q^{4N}$ and $q^N$ on the right-hand side of \eqref{eq:Fk-F}. First, $N$ is not a square and $4N$ is not a square, so the contributions from $A$ vanish. Next, by \eqref{eq:Am} and Lemma~\ref{lem:facts}(i),
\[
[q^{4N}]A^2-[q^N]A^2=r_2(4N)+r_2(N)=2r_2(N).
\]
Since $r_2(N)$ is even for $N\equiv3,5\pmod8$ by Lemma~\ref{lem:facts}(ii), the contribution of the term $8mA^2$ is divisible by $32$. Similarly,
\[
[q^{4N}]A^3-[q^N]A^3=r_3(4N)+r_3(N)=2r_3(N),
\]
so the contribution of $16mA^3$ is divisible by $32$. Finally, modulo $2$,
\[
A(q)^4\equiv A(q^4).
\]
Since $N$ is odd, the coefficient of $q^N$ in $A(q^4)$ is $0$, while the coefficient of $q^{4N}$ in $A(q^4)$ equals the coefficient of $q^N$ in $A(q)$, which is also $0$. Thus $[q^N]A^4$ and $[q^{4N}]A^4$ are both even, and the contribution of $16mA^4$ is divisible by $32$. We conclude that
\begin{equation}\label{eq:reduction1}
M_{1+4m}(4N)-M_{1+4m}(N)\equiv M(4N)-M(N)\pmod{32}
\end{equation}
for all $m\ge0$ and $N\equiv3,5\pmod8$.

\subsection{The case $k=1$}

Modulo $32$, the factorization \eqref{eq:factor} gives
\begin{equation}\label{eq:Fmod32}
F(q)\equiv1+2A+4B+8AB+16e_2\pmod{32}.
\end{equation}
Since $N\equiv3,5\pmod8$, we have $N$ odd and non-square, so $[q^N]A=[q^{4N}]A=0$. Moreover, $d(4N)=3d(N)$ because $N$ is odd. Thus
\begin{equation}\label{eq:diffMcomponents}
M(4N)-M(N)
\equiv 8d(N)+8\bigl([q^{4N}]AB-[q^N]AB\bigr)
+16\bigl([q^{4N}]e_2-[q^N]e_2\bigr)\pmod{32}.
\end{equation}
We prove that the last term vanishes and that the middle difference is congruent to $d(N)$ modulo $4$.

\subsubsection*{The $e_2$ term}

By Lemma~\ref{lem:e2},
\[
2\bigl([q^{4N}]e_2-[q^N]e_2\bigr)
=\bigl([q^{4N}]B^2-[q^N]B^2\bigr)
-\bigl(\sigma_1(4N)-\sigma_1(N)\bigr)
+\bigl(d(4N)-d(N)\bigr).
\]
We examine the three terms on the right modulo $4$.

For $N$ odd, pairing the terms $j$ and $N-j$ in the convolution defining $[q^N]B^2$ gives
\[
[q^N]B^2=2\sum_{1\le j<N/2}d(j)d(N-j).
\]
A product $d(j)d(N-j)$ is odd exactly when both $j$ and $N-j$ are squares. The number of such unordered pairs is $\frac12 r_2(N)$, and hence
\[
[q^N]B^2\equiv r_2(N)\pmod4.
\]
Similarly,
\[
[q^{4N}]B^2=2\sum_{1\le j<2N}d(j)d(4N-j)+d(2N)^2.
\]
Since $d(2N)=2d(N)$ is even, $d(2N)^2\equiv0\pmod{16}$. The remaining sum is congruent modulo $4$ to the number of unordered pairs of positive squares summing to $4N$, which equals $\frac12r_2(4N)$ because $4N$ is not twice a square. Thus
\[
[q^{4N}]B^2\equiv r_2(4N)\pmod4.
\]
By Lemma~\ref{lem:facts}(i), $r_2(4N)=r_2(N)$, so $[q^{4N}]B^2-[q^N]B^2\equiv0\pmod4$.

Since $N$ is odd, $\sigma_1(N)$ is even (it is a sum of an even number of odd divisors), and $d(N)$ is even. Hence
\[
\sigma_1(4N)-\sigma_1(N)=6\sigma_1(N)\equiv0\pmod4,
\]
and
\[
d(4N)-d(N)=2d(N)\equiv0\pmod4.
\]
Consequently $2\bigl([q^{4N}]e_2-[q^N]e_2\bigr)$ is divisible by $4$, which proves
\begin{equation}\label{eq:e2diff}
[q^{4N}]e_2-[q^N]e_2\equiv0\pmod2.
\end{equation}

\subsubsection*{The $AB$ term}

Writing the coefficient of $AB$ as a convolution, we obtain
\begin{equation}\label{eq:ABdiff}
[q^{4N}]AB-[q^N]AB=P_N-S_N,
\end{equation}
where
\[
P_N:=\sum_{\substack{j\ge1\\ j^2<N}}
\left(d\bigl(4(N-j^2)\bigr)-(-1)^j d(N-j^2)\right)
\]
and
\[
S_N:=\sum_{\substack{m\ge1,\ m\ \mathrm{odd}\\ m^2<4N}}d(4N-m^2).
\]

We first evaluate $P_N$ modulo $4$. If $j$ is even, then $N-j^2$ is odd and $d(4(N-j^2))=3d(N-j^2)$, so the summand equals $2d(N-j^2)$. Modulo $4$, this is $2$ exactly when $N-j^2$ is a square. The number of positive pairs $(j,y)$ with $j$ even, $y$ odd, and $j^2+y^2=N$ is $\frac12r_2(N)$. Hence the even-$j$ part of $P_N$ is congruent to $r_2(N)$ modulo $4$.

If $j$ is odd, write $N-j^2=2^st$ with $s\ge1$ and $t$ odd. Then
\[
d(N-j^2)=(s+1)d(t),\qquad d\bigl(4(N-j^2)\bigr)=(s+3)d(t),
\]
and therefore
\[
d\bigl(4(N-j^2)\bigr)+d(N-j^2)=(2s+4)d(t)\equiv2s\,d(t)\pmod4.
\]
This is $2$ modulo $4$ exactly when $s$ is odd and $t$ is a square. In that case $N-j^2=2(2^{(s-1)/2}y)^2=2u^2$ for some $u\ge1$, and the correspondence between $(j,t)$ and $(j,u)$ is bijective. Thus the odd-$j$ part of $P_N$ is congruent to $2R(N)$ modulo $4$, where
\[
R(N)=\#\{(j,u)\in\bN^2:\ j^2+2u^2=N\}.
\]
We have proved
\begin{equation}\label{eq:PN}
P_N\equiv r_2(N)+2R(N)\pmod4.
\end{equation}

Suppose first that $N\equiv3\pmod8$. Then $r_2(N)=0$, and Lemma~\ref{lem:facts}(iii) gives $R(N)\equiv d(N)/2\pmod2$, so \eqref{eq:PN} yields $P_N\equiv d(N)\pmod4$. Suppose next that $N\equiv5\pmod8$. A number of the form $j^2+2u^2$ with $j$ odd is congruent to $1$ or $3\pmod8$, so $R(N)=0$. By the Jacobi two-square theorem,
\[
r_2(N)=d_1(N)-d_3(N)=d(N)-2d_3(N).
\]
Since $N\equiv1\pmod4$ and $N$ is not a square, the involution $d\mapsto N/d$ on the divisors congruent to $3\pmod4$ is fixed-point-free, and hence $d_3(N)$ is even. Therefore $r_2(N)\equiv d(N)\pmod4$. Thus in either case
\begin{equation}\label{eq:PNfinal}
P_N\equiv d(N)\pmod4.
\end{equation}

We now turn to $S_N$. For each odd $m$, we have $m^2\equiv1\pmod8$, and since $4N\equiv4\pmod8$, the integer $M:=4N-m^2$ satisfies $M\equiv3\pmod8$. By Lemma~\ref{lem:facts}(ii), $d(M)$ is even and $d(M)/2\equiv r_3(M)\pmod2$. Therefore
\[
\frac{S_N}{2}\equiv\sum_{\substack{m\ge1,\ m\ \mathrm{odd}\\ m^2<4N}}r_3(4N-m^2)\pmod2.
\]
The right-hand side counts, modulo $2$, the positive ordered quadruples $(m,a,b,c)$ with $m$ odd and $m^2+a^2+b^2+c^2=4N$. As $m^2\equiv1\pmod8$ and $4N\equiv4\pmod8$, we have $a^2+b^2+c^2\equiv3\pmod8$; since a square is $0,1$, or $4$ modulo $8$, this forces $a,b,c$ all to be odd. Thus the count is the cardinality of
\[
X_N:=\{(x_1,x_2,x_3,x_4)\in\bN^4:\ x_i\ \mathrm{odd},\ x_1^2+x_2^2+x_3^2+x_4^2=4N\}.
\]
On $X_N$, the symmetric group $S_4$ acts by permuting the four coordinates. An orbit corresponding to multiplicities $m_1,\dots,m_r$ has size $4!/(m_1!\cdots m_r!)$; every such orbit has even size except the orbit consisting of a single tuple with all four coordinates equal. Such an all-equal tuple would satisfy $4x_1^2=4N$, i.e.\ $N=x_1^2$, which is impossible for $N\equiv3,5\pmod8$. Hence $|X_N|$ is even, so $S_N/2\equiv0\pmod2$ and
\begin{equation}\label{eq:S}
S_N\equiv0\pmod4.
\end{equation}
Combining \eqref{eq:ABdiff}, \eqref{eq:PNfinal}, and \eqref{eq:S},
\[
[q^{4N}]AB-[q^N]AB\equiv d(N)\pmod4.
\]

Returning to \eqref{eq:diffMcomponents}, and using \eqref{eq:e2diff}, we obtain
\[
M(4N)-M(N)\equiv8d(N)+8d(N)\equiv16d(N)\equiv0\pmod{32},
\]
because $d(N)$ is even. Together with \eqref{eq:reduction1}, this proves the first assertion of Conjecture~\ref{conj:main}.

\section{The congruence for $k\equiv4\pmod8$}\label{sec:part2}

We first establish the case $k=4$.

\subsection{The case $k=4$}

Modulo $128$, we have
\[
P(q)^4\equiv1+16B+64e_2+96B^2\pmod{128}.
\]
By Lemma~\ref{lem:e2},
\[
64e_2(q)=32B(q)^2-32\sum_{n\ge1}\bigl(\sigma_1(n)-d(n)\bigr)q^n.
\]
The coefficient of $B(q)^2$ is therefore $32+96=128\equiv0\pmod{128}$, and hence
\[
P(q)^4\equiv1+\sum_{n\ge1}\bigl(48d(n)-32\sigma_1(n)\bigr)q^n\pmod{128}.
\]
On the other hand, $\phi(-q)^4-1$ is divisible by $8$ and $P(q)^4-1$ is divisible by $16$, so
\[
\bigl(\phi(-q)^4-1\bigr)\bigl(P(q)^4-1\bigr)\equiv0\pmod{128}.
\]
It follows from \eqref{eq:factor} that
\[
F(q)^4\equiv\phi(-q)^4+\bigl(P(q)^4-1\bigr)\pmod{128}.
\]
Since $\phi(-q)=\sum_{m\in\mathbb Z}(-1)^m q^{m^2}$, the coefficient of $q^n$ in $\phi(-q)^4$ is $(-1)^nR_4(n)$. Therefore, for every $n\ge1$,
\begin{equation}\label{eq:M4formula}
M_4(n)\equiv(-1)^nR_4(n)+48d(n)-32\sigma_1(n)\pmod{128}.
\end{equation}

Now let $N$ be odd. By Jacobi's formula \eqref{eq:jacobi4},
\[
R_4(N)=8\sigma_1(N),\qquad R_4(4N)=24\sigma_1(N),
\]
and $d(4N)=3d(N)$, $\sigma_1(4N)=7\sigma_1(N)$. Substituting in \eqref{eq:M4formula} gives
\begin{align*}
M_4(4N)-M_4(N)
&\equiv\bigl(24+8\bigr)\sigma_1(N)+48\cdot2d(N)-32\cdot6\sigma_1(N)\\
&\equiv96\bigl(\sigma_1(N)+d(N)\bigr)\pmod{128}.
\end{align*}
For odd $N$, every divisor $e$ of $N$ is odd, and $e+1$ is congruent to $2$ modulo $4$ if $e\equiv1\pmod4$ and to $0$ modulo $4$ if $e\equiv3\pmod4$. Thus
\[
\sigma_1(N)+d(N)=\sum_{e\mid N}(e+1)\equiv2d_1(N)\pmod4.
\]
If $N\equiv5\pmod8$, then $N\equiv1\pmod4$ and $N$ is not a square. The involution $e\mapsto N/e$ preserves the divisors congruent to $1\pmod4$ and has no fixed point, so $d_1(N)$ is even. Hence $4\mid\bigl(\sigma_1(N)+d(N)\bigr)$, and since $96\cdot4$ is divisible by $128$,
\begin{equation}\label{eq:k4}
M_4(4N)\equiv M_4(N)\pmod{128}.
\end{equation}

\subsection{Reduction to $k=4$}

Now write $k=4+8m$ with $m\ge0$. From the expansion of $F(q)^4$ in Section~\ref{sec:part1}, we have $F(q)^4=1+8W(q)$ with
\[
W(q)\equiv A+A^2\pmod2.
\]
Squaring gives
\[
F(q)^8=(1+8W)^2=1+16Z,\qquad Z:=W+4W^2.
\]
Since $16^j$ is divisible by $128$ for $j\ge2$, we obtain
\[
F(q)^{8m}=(1+16Z)^m\equiv1+16mZ\pmod{128},
\]
and therefore
\begin{equation}\label{eq:Fk-F4}
F(q)^k-F(q)^4
\equiv16mW+64mW^2\pmod{128}.
\end{equation}

Let $N\equiv5\pmod8$. The coefficient difference of $8W$ between $q^{4N}$ and $q^N$ is $M_4(4N)-M_4(N)$, which is divisible by $128$ by \eqref{eq:k4}. Hence the coefficient difference of $16mW$ is divisible by $128$ (indeed, by $256$).

It remains to consider $64mW^2$. Modulo $2$,
\[
W(q)^2\equiv(A+A^2)^2\equiv A^2+A^4\equiv A(q^2)+A(q^4).
\]
Because $N$ is odd and non-square, and because $2N$ is not a square ($\nu_2(2N)=1$ is odd), the coefficients of $q^N$ and $q^{4N}$ in $A(q^2)+A(q^4)$ are both zero:
\[
[q^N]A(q^2)=[q^N]A(q^4)=0,
\]
and
\[
[q^{4N}]A(q^2)+[q^{4N}]A(q^4)=[q^{2N}]A(q)+[q^N]A(q)=0.
\]
Thus $[q^N]W^2$ and $[q^{4N}]W^2$ are both even, and the coefficient difference of $64mW^2$ is divisible by $128$. It follows from \eqref{eq:Fk-F4} that
\[
M_{4+8m}(4N)\equiv M_{4+8m}(N)\pmod{128}.
\]
This proves the second assertion of Conjecture~\ref{conj:main}.

\section{Concluding remarks}\label{sec:conclusion}

We have completed the proof of both parts of Conjecture~\ref{conj:main}. The reduction of $F(q)^{1+4m}$ modulo $32$ and that of $F(q)^{4+8m}$ modulo $128$ isolate the cases $k=1$ and $k=4$; the remaining arithmetic difficulties are concentrated in the parity of coefficients of $AB$ and in the elementary symmetric series $e_2(q)$. The restrictions $N\equiv3,5\pmod8$ and $N\equiv5\pmod8$ are used precisely where the relevant representation numbers and divisor functions acquire the required parity.

\section{Declaration of AI use} 
ChatGPT was used to assist in exploring
possible proof strategies and writing. All AI-assisted arguments and suggestions
were independently verified and revised as necessary by the author, who takes full
responsibility for the content of the article.

\end{document}